\documentclass[11pt,a4paper]{article}
\usepackage[T1]{fontenc}
\usepackage[margin=30mm,top=27mm,bottom=29mm,headheight=15pt]{geometry}
\usepackage{amsmath,amsthm,mathtools}
\usepackage{newtxtext,newtxmath}
\usepackage{microtype,booktabs,enumitem,xcolor,fancyhdr}
\usepackage{hyperref}
\definecolor{ink}{HTML}{1C466C}
\definecolor{slate}{HTML}{465E70}
\hypersetup{colorlinks=true,linkcolor=ink,citecolor=ink,urlcolor=ink,
 pdftitle={Uniqueness of the complex SIC in dimension four},pdfauthor={Xuan Li},
 pdfsubject={Equiangular complex lines and Weyl-Heisenberg covariance}}
\setlist{leftmargin=*,itemsep=2pt,topsep=4pt}
\newtheorem{theorem}{Theorem}[section]
\newtheorem{lemma}[theorem]{Lemma}
\newtheorem{proposition}[theorem]{Proposition}
\newtheorem{corollary}[theorem]{Corollary}
\newtheorem{certificate}[theorem]{Certificate}
\numberwithin{equation}{section}
\DeclareMathOperator{\rank}{rank}
\DeclareMathOperator{\diag}{diag}
\DeclareMathOperator{\Rea}{Re}
\DeclareMathOperator{\ima}{Im}
\DeclareMathOperator{\tr}{tr}
\newcommand{\C}{\mathbb C}
\newcommand{\R}{\mathbb R}
\newcommand{\Q}{\mathbb Q}
\newcommand{\Fp}{\mathbb F_{181}}
\newcommand{\ii}{\mathrm i}
\newcommand{\T}{\mathsf T}
\newcommand{\ip}[2]{\langle #1,#2\rangle}
\newcommand{\norm}[1]{\lVert #1\rVert}
\newcommand{\refc}{^{\circ}}
\newcommand{\one}{\mathbf 1}
\newcommand{\src}[2]{\href{https://github.com/motives3/sic4-lean/blob/v1.0.0/lean/#1.lean}{\texttt{#2}}}
\newcommand{\modu}[1]{\src{Sic4/#1}{#1}}
\newcommand{\archivefile}[2]{\href{https://github.com/motives3/sic4-lean/blob/v1.0.0/#1}{#2}}
\newcommand{\doi}[2]{\href{https://doi.org/#1}{#2}}
\title{\bfseries\LARGE Uniqueness of the complex SIC in dimension four}
\author{Xuan Li}
\date{}
\begin{document}
\maketitle
\vspace{-1.6em}
\begin{abstract}
We prove that any two sets of sixteen distinct equiangular lines in
$\C^4$ are unitarily equivalent. In particular, every such set is a
Weyl--Heisenberg orbit. If four lines admit unit representatives
with all six inner products positive, the overlaps of the other
twelve with these representatives encode one parity class of
permutations of the roots of a quartic. A unitary interchanging two
of the four lines exchanges the two completions. To find such a quartet, we
compare Gram matrices of functions on ordered triples of lines with
those of a fixed example. A finite certificate forces equality of the
matrices. Multiplication by the three overlaps around a triangle then
recovers a local constraint from these averages. The classification
and the finite checks have been formalized in Lean~4.
\end{abstract}

\section{Introduction}

A set of $d^2$ equiangular lines in $\C^d$ gives a symmetric
informationally complete measurement, or SIC, by dividing the orthogonal
projector onto each line by $d$ \cite{renes}. We use SIC also for the
set of lines. In dimension four one can construct a SIC starting with a
single line and applying sixteen prescribed unitary transformations.
Can one recover such an action from the angles alone?

\begin{theorem}\label{thm:main}
Let $v_0,\ldots,v_{15}$ be unit vectors on distinct lines in $\C^4$.
Suppose that $|\ip{v_i}{v_j}|^2=c$ for all $i\ne j$. Then $c=1/5$.
For the vectors $v_i\refc$ in \eqref{eq:array}, there are a unitary
matrix $U$, a permutation $\sigma$ of the sixteen labels and scalars
$z_i$ of modulus one such that
\[
             Uv_i=z_i v_{\sigma(i)}\refc\qquad (0\le i<16).
\]
\end{theorem}

\begin{corollary}\label{cor:wh}
Every four-dimensional SIC is a Weyl--Heisenberg orbit. More precisely,
there are unitaries $X,Y$ with $X^4=Y^4=I$ and $YX=\ii XY$ such that
the lines are the translates of one of them by $X^aY^b$,
$0\le a,b<4$.
\end{corollary}

In the projective unitary group the images of $X$ and $Y$ commute.
They generate a copy of $(\mathbb Z/4\mathbb Z)^2$, since the orbit
has sixteen elements. This proves the four-dimensional case of the
conjecture recorded by Benoist \cite{benoist} that every SIC in
$\C^d$ is an orbit of an abelian subgroup of $\mathrm{PU}(d)$ of order
$d^2$. Iverson and Mixon \cite[Problem~25(a)]{iverson} ask whether
a complex SIC can lack Weyl--Heisenberg symmetry.
Corollary~\ref{cor:wh} rules this out in dimension four.

\subsection*{What was known in dimension four}

For a fixed Weyl--Heisenberg representation, one can classify its SIC
orbits by solving the equiangularity equations for a generating line,
called a fiducial. Appleby et al.\
\cite[\S6]{appleby} solved these equations in dimension four. The
256 fiducial lines split into sixteen orbits under the fixed action.
Clifford unitaries act transitively on these sixteen SICs.
This classification applies to a given SIC once one knows that a
unitary change of coordinates puts it in orbit form.

Cobucci et al.\ \cite[p.~060201-4]{cobucci} state uniqueness up to
unitary and antiunitary transformations. They cite Zhu, Teo and Englert
\cite[\S III]{zhu}, who study the symmetries and regroupings of the
known solutions under the assumption that earlier numerical searches
for fiducials were exhaustive. Complex conjugation preserves
our reference set (Lemma~\ref{lem:action}), so allowing antiunitaries
does not enlarge its equivalence class. The question is whether any
SIC lies outside that class.

The restricted defect calculations of Bruzda, Goyeneche and
\.Zyczkowski \cite[Proposition~3]{bruzda} address local isolation
of the known configurations. A second isolated orbit would evade
such a test. Samuel and Gedik \cite[\S\S4.1 and 5]{samuel} searched
over Gram matrices without imposing symmetry. Their four-dimensional
samples all matched the known solution. Theorem~\ref{thm:main}
establishes this for every configuration. In dimension three the
classification gives a continuous family \cite[Corollary~4.7]{szollosi}.

\subsection*{Finding a small configuration}

Our proof begins with a feature of the known example that can be
recognized without choosing coordinates. Four lines in a four-dimensional
SIC form a \emph{positive quartet} if they admit unit representatives
with all six inner products positive. These representatives form a
basis. For any one of the other lines the
four overlaps with this basis, suitably normalized, must be the roots
of a single quartic. Equiangularity forbids two of the twelve orderings
from differing by a transposition. Since $|S_4|=24$, the twelve
orderings must form one parity class. Interchanging two anchors
aligns the classes, giving uniqueness up to unitary equivalence.

How can one force a quartet? The phase of a product of inner products
around a triangle is independent of the phases of the three vectors.
With the labels fixed, the full array of these phases determines a
SIC up to a unitary transformation \cite[Theorem~3]{aff}. See also
the complete-graph case of Chien and Waldron \cite[Theorem~2.2]{chien}.
Here no matching of labels is available. Instead, we look for one edge
on which the fourteen incident triangle phases have a special form.

The first two moments of their real parts are the same on every edge.
In the reference configuration the third moment distinguishes the
edges within the four quartets from those between them. We use it
to assign a weight to every edge. Sections~\ref{sec:frames}--\ref{sec:edges}
give a linear system whose nonzero solutions reveal a quartet.

To show that the weights solve this system for an arbitrary SIC, we
compare two Gram matrices of functions on ordered triples with their
reference counterparts. We multiply selected functions successively
by the normalized overlaps on the three sides of a triangle. Their
product is the triangle phase. Only reference triples with that
phase can contribute to the resulting expansion
(Proposition~\ref{prop:transfer}). This gives the edge equations
one triangle at a time, even though the expansion may change with
the triangle.

Sections~\ref{sec:transfer} and~\ref{sec:end} carry out this recovery.
To prove the Gram identities we use ten further matrices. All twelve
depend on the same graph sums, and their positivity constraints
together force the reference values (Sections~\ref{sec:graphs}
and~\ref{sec:sep}). Section~\ref{sec:lean} gives the formal statements.
Appendix~\ref{sec:check} gives the finite tests. Appendix~\ref{sec:records}
describes the graph data and works out a determinant example.

\section{Frame identities and the reference configuration}\label{sec:frames}

We take the inner product conjugate linear in the first variable.
Write $G_{ij}=\ip{v_i}{v_j}$, $q=\sqrt5$ and $Z=qG$. A superscript
$\circ$ will indicate the reference configuration. We write $J$ for
an all-ones matrix of the indicated size and $A^\dagger$ for conjugate
transpose.

\begin{lemma}\label{lem:moments}
Under the hypotheses of Theorem~\ref{thm:main}, $c=1/5$, $G^2=4G$,
and for any four labels, with repetitions allowed,
\begin{equation}\label{eq:tensor}
 \sum_l G_{il}G_{lj}G_{kl}G_{lm}
  =\frac45\big(G_{ij}G_{km}+G_{im}G_{kj}\big).
\end{equation}
\end{lemma}
\begin{proof}
For $P_i=v_iv_i^\dagger$, the trace Gram matrix $(\tr P_iP_j)_{ij}$
equals $(1-c)I+cJ$. Distinctness gives $0\le c<1$, so these projectors
form a real basis of the Hermitian matrices. Since both $\sum_iP_i$
and $(1+15c)I$ have the same pairing with every $P_j$, they coincide.
Taking traces gives $1+15c=4$, and $\sum_iP_i=4I$ gives $G^2=4G$.

On the symmetric square of $\C^4$, the frame operator
$\sum_i P_i\otimes P_i$ has trace 16 and squared Hilbert--Schmidt norm
$16+240/25=128/5$. This equals $16^2/10$, so its ten eigenvalues are
all $8/5$. On the full tensor square the operator is therefore $8/5$
times the orthogonal projection onto the symmetric square.
Taking its matrix elements gives \eqref{eq:tensor}.
\end{proof}

Set $t=\sqrt{2+q}$. The following representatives use coordinates
of Belovs \cite{belovs} as displayed by Bengtsson
\cite[eqs.~(32)--(33)]{bengtsson}. For each of the four columns of
the matrix below take the four indicated sign changes and divide by
$\sqrt{5+q}$.
\begin{equation}\label{eq:array}
 \frac{1}{\sqrt{5+q}}\,\diag(1,a,b,ab)
 \begin{pmatrix}
 t&\ii&\ii&\ii\\
 1&t&\ii&1\\
 1&1&t&-\ii\\
 1&-\ii&-1&t
 \end{pmatrix},
 \qquad a,b\in\{1,-1\}.
\end{equation}
Number the lines by columns, with sign pairs $++,+-,-+,--$ in that
order within each column, starting at label 0. Call the four lines
from one column a \emph{block}.

\begin{lemma}\label{lem:action}
The reference lines form a SIC. Each block is a positive quartet.
There is a transitive Weyl--Heisenberg action on the sixteen lines,
and a symmetry fixing label $0$ that permutes the other fifteen labels
in five cycles of length three. Complex conjugation preserves the set
of lines.
\end{lemma}
\begin{proof}
For $z=(z_0,z_1,z_2,z_3)$ let
\[
 Rz=(z_0,z_3,z_1,z_2),\qquad
 Bz=(\ii z_1,z_0,z_3,-\ii z_2).
\]
Both maps permute the lines and preserve the block partition. In fact
$R$ fixes $0$ and has cycles
$(1\,2\,3)$, $(4\,10\,12)$, $(5\,8\,15)$,
$(6\,9\,13)$, $(7\,11\,14)$ on the remaining labels.
Set $X=e^{\pi\ii/4}B$ and $Y=RXR^{-1}$. Direct substitution gives
$X^4=Y^4=I$ and $YX=\ii XY$. The label of $X^aY^bv_0\refc$,
with row $a$ and column $b$ starting at zero, is
\[
 \begin{pmatrix}0&10&2&8\\4&15&6&13\\1&11&3&9\\5&14&7&12\end{pmatrix}.
\]
It suffices to check overlaps with label $0$, and by $R$ only those
with $1,4,5,6,7$. The first is $(t^2-1)/(5+q)=1/q$.
For the second block the unnormalized overlaps have the form
$a t+b+\ii(t-ab)$, of squared modulus $2(t^2+1)=(5+q)^2/5$.
All six overlaps in the first block equal $1/q$. Transitivity on
blocks proves positivity for the other three after rephasing.
Finally, conjugation fixes the first block pointwise. In the other
blocks it changes the signs of both $a,b$, of $b$ alone, and of $a$
alone, respectively, up to a common factor $-1$ on each vector.
\end{proof}

\section{Completing a positive quartet up to unitary equivalence}\label{sec:quartet}

\begin{proposition}\label{prop:quartet}
Every SIC in $\C^4$ with a positive quartet is unitarily equivalent
to \eqref{eq:array}.
\end{proposition}

Choose positive representatives $b_1,\ldots,b_4$ for the quartet.
Put $\delta=5-q$, $\rho=(3-q)/4$, $s=\sqrt{2+2q}$ and let
$(Mv)_j=q\ip{b_j}{v}$. The diagonal entries of $MM^\dagger$ are
5 and the other entries are $q$. Thus
$MM^\dagger=\delta I+qJ$ is invertible, with inverse
$(I-\rho J)/\delta$. Writing $S(u)=\sum_j u_j$ gives
\begin{equation}\label{eq:reconstruct}
 \delta\ip{v}{w}=\ip{Mv}{Mw}-\rho\,\overline{S(Mv)}S(Mw).
\end{equation}

\begin{lemma}\label{lem:roots}
For each of the twelve exterior lines, choose its unit representative
$v$ so that $S(Mv)$ is positive real. Then the entries of $u=Mv$
are the four roots, in some order, of
\begin{equation}\label{eq:quartic}
       T^4-sT^3+(1+q)T^2-sT+1.
\end{equation}
For two different positions with entries $U,V$, put $x=\Rea(U\bar V)$.
Then
\begin{equation}\label{eq:P}
 P(x)=0,\qquad P(X)=X(X-g)(X^2-g),\qquad g=(q-1)/2.
\end{equation}
In particular the roots are distinct.
\end{lemma}
\begin{proof}
Every entry has modulus one. By \eqref{eq:reconstruct},
$|S(u)|^2=(4-\delta)/\rho=s^2$, which justifies the phase choice.
The second moment supplies another constraint. For
$F(v)=\sum_j\ip{b_j}{v}^2$, the tensor-square identity gives
\[
  \sum_l |F(v_l)|^2=\frac85\sum_{j,k}\ip{b_j}{b_k}^2
             =4(8/5)^2.
\]
Each of the four $b_j$ contributes $(8/5)^2$ to the left side.
Consequently $F(v)$ vanishes on the twelve exterior lines, so
$\sum_j u_j^2=0$. The elementary symmetric functions of the entries
satisfy $e_1=s$ and $e_2=s^2/2=1+q$. Since
$e_{4-j}=e_4\overline{e_j}$, we have $e_4=1$ and $e_3=s$.

Let $a,p$ be the sum and product of $U,V$, and $b,d$ those of the
other two entries. Write $L=2+2x$, so $a^2=pL$. Comparing coefficients
in \eqref{eq:quartic} gives
\[
 a+b=pb+da=s,\qquad ab+p+d=1+q,\qquad pd=1.
\]
It follows that $(p-1)(pb-a)=0$. If $p=1$, then $d=1$,
$ab=q-1$ and $a^2+b^2=4$. Thus $L(4-L)=(q-1)^2$, or $x^2=g$.
If $a=pb$, then $L=ab$ and
$s^2=L(p+d+2)=L(3+q-L)$, or $x(x-g)=0$.
This proves \eqref{eq:P}. As $P(1)\ne0$, no two entries coincide.
\end{proof}

\begin{proof}[Proof of Proposition~\ref{prop:quartet}]
Two exterior lines give different orderings of the roots, since $M$ is
invertible. Suppose two orderings differ by a transposition of $U,V$.
Their ordinary inner product is $4-|U-V|^2$. By
\eqref{eq:reconstruct}, the corresponding unit vectors have inner
product $1-|U-V|^2/\delta$. Its modulus is $1/q$. This requires
$|U-V|^2=4$ or $6-2q$, hence $\Rea(U\bar V)=-1$ or $q-2$.
Neither value is a root of $P$, since $0<q-2<g<\sqrt g<1$.

Fix an ordering of the roots. The twelve permutations that occur
form a subset $A$ of $S_4$. For each transposition $\eta$,
$A\eta$ is disjoint from $A$, hence is its complement. Membership
therefore changes at each transposition. Since transpositions generate
$S_4$, $A$ is precisely one parity class.

Both classes occur for the same four anchor lines. Indeed, interchanging
$b_1,b_2$ while fixing $b_3,b_4$ preserves their Gram matrix. As they
form a basis, this defines a unitary. It swaps the first two coordinates
of $Mv$ and preserves the normalization $S(Mv)=s$. Hence it sends the
twelve exterior lines to a disjoint set of twelve. These are the only
two completions, since each ordering specifies a single line.
See also the regrouping of fiducials in \cite[\S III.D]{zhu}.

Apply this description also to the first block of the reference SIC.
If necessary, interchange two reference anchors to align the parity
classes. The four anchor images are the vectors
with $q$ in one coordinate and 1 elsewhere, and the twelve other
images now agree as sets. Match equal images. Formula
\eqref{eq:reconstruct} identifies all pairwise inner products.
Equivalently, composing $M$ with the inverse reference map gives
the required unitary on $\C^4$. Undoing the phase choices proves the
claim.
\end{proof}

\section{Recognizing a quartet from its edges}\label{sec:edges}

For distinct $a,b,c$ define
\[
 \tau_{abc}=Z_{ab}Z_{bc}Z_{ca},\qquad x_{abc}=\Rea\tau_{abc}.
\]
The product has modulus one and is invariant under rephasing. The real
part is symmetric in all three indices. We call the list of fourteen
values $(x_{abk})_{k\ne a,b}$ on an edge $ab$ \emph{restricted} if its
entries belong to
\[
        \mathcal A=\{1,0,g,u,-u\},\qquad u=\sqrt g.
\]

\begin{lemma}\label{lem:lists}
The lists satisfy
\begin{equation}\label{eq:lists}
 \sum_{k\ne a,b}x_{abk}=2q,\qquad
 \sum_{k\ne a,b}x_{abk}^2=6,\qquad
 \sum_{k\ne a,b,c} x_{abk}x_{ack}=1 .
\end{equation}
A restricted list has multiplicities $2,4,4,2,2$ in the displayed
order of $\mathcal A$.
\end{lemma}
\begin{proof}
Extend the formulas for $\tau$ and $x$ to repeated labels temporarily.
By $G^2=4G$, $\sum_k\tau_{abk}=4q$. By \eqref{eq:tensor},
$\sum_k\tau_{abk}^2=8$. Here $\tau_{aba}=\tau_{abb}=q$.
Removing the endpoint terms and using
$2x_{abk}^2=1+\Rea(\tau_{abk}^2)$ off the edge gives the first two
claims. For distinct $a,b,c$, the same tensor identity gives
\[
 \sum_k\tau_{abk}\tau_{ack}=8,\qquad
 \sum_k\tau_{abk}\overline{\tau_{ack}}=4+4q\tau_{abc}.
\]
Half the real part of their sum is $6+2q x_{abc}$. The three omitted
terms contribute $5+2q x_{abc}$.

The numbers $1,g,u,gu$ form a rational basis of $\Q(u)$, since $g$
has norm $-1$ in $\Q(q)$ and hence is not a square there. Comparing
coefficients in the first sum, with $2q=2+4g$, gives two ones, four
copies of $g$, and equal numbers of $u$ and $-u$. The second sum,
with $g^2=1-g$, then gives four entries with absolute value $u$.
\end{proof}

\begin{proposition}\label{prop:edges}
A four-dimensional SIC contains a positive quartet if and only if
there exist real edge weights $y_{ab}=y_{ba}$, not all zero, with
\begin{equation}\label{eq:edge}
 P(x_{abc})\big(y_{ab}-x_{abc}y_{bc}\big)=0
                   \quad\text{for all distinct }a,b,c .
\end{equation}
\end{proposition}
\begin{proof}
Given a quartet, set its six weights equal to 1 and all others to
zero. An interior triangle has $x=1$. For a triangle meeting the
quartet in exactly two lines the real part is
$\Rea(U\bar V)$ from Lemma~\ref{lem:roots}, so $P(x)=0$.
All other triangles have zero weights throughout.

Conversely choose $ab$ with $y_{ab}\ne0$. At an exterior label $k$
with $P(x_{abk})\ne0$, the three cyclic equations give
\[
        y_{ab}=x_{abk}y_{bk}=x_{abk}^2 y_{ka}=x_{abk}^3y_{ab}.
\]
Hence $x_{abk}=1$ and the three weights agree. In particular every
nonzero edge has a restricted list. Choose $c$ with $x_{abc}=1$ by
Lemma~\ref{lem:lists}. All three edges of this triangle now have
restricted lists.

Keep only the thirteen positions outside $a,b,c$. Each list has a
single remaining one and four zeros. At a fixed position $k$ put
$z=\tau_{abk}$, $w=\tau_{bck}$, $v=\tau_{cak}$. Cancellation gives
$zwv=\tau_{abc}=1$. If two of the real parts equal $g$, the third is
1 or $2g^2-1$. The latter lies outside $\mathcal A$. Two zeros likewise
force the third real part to be 1, since $-1\notin\mathcal A$.

Suppose two ones never occur in the same position. By
\eqref{eq:lists}, any two of the shortened lists have inner product 1.
In the basis $1,g,u,gu$ its constant coefficient counts just the pairs
$(1,1)$ and $(g,g)$. Each pair of lists must therefore meet at $(g,g)$,
where the third list has its unique one. Thus every one has two
neighbours equal to $g$, and two zeros cannot coincide. The three
sets of positions carrying a zero or a one would be disjoint, requiring
$3\cdot5>13$ positions. This contradiction gives two simultaneous
ones. The product relation gives the third. All four triangle products
on these four labels are now 1. Making the three overlaps at $a$
positive makes the other three positive as well.
\end{proof}

\subsection*{Why the third moment?}
Which statistic of a list can distinguish edges inside a reference
block from edges joining two blocks? Its sum and sum of squares are
the same on every edge by Lemma~\ref{lem:lists}. The cubic sum
distinguishes the two cases. We use the shifted weight
\begin{equation}\label{eq:weights}
       w_{ab}=7q-12-\sum_{k\ne a,b}x_{abk}^3.
\end{equation}
For the reference array,
\begin{equation}\label{eq:referenceweights}
 w_{ab}\refc=
 \begin{cases}
 3(q-2)&\text{if $a,b$ lie in one block},\\
 0&\text{otherwise}.
 \end{cases}
\end{equation}
Indeed a within-block list is restricted by Lemma~\ref{lem:roots},
so its cubic sum is $2+4g^3=4q-6$. For a cross-block pair, transitivity
and $R$ reduce the computation to $a=0$, $b=4,5,6,7$. Substitution
from \eqref{eq:array} gives $7q-12$ in each case. This finite identity
is also checked in \modu{LinkWalsh} in the basis $1,q,t,qt$ over
$\Q$. Thus $w\refc$ is $3(q-2)$ times the sum of the four
quartet solutions of Proposition~\ref{prop:edges}. Since
\eqref{eq:edge} is homogeneous, $w\refc$ solves it as well.

We next show that \eqref{eq:weights} solves the same equations on the
unknown configuration and that its total weight is positive.

\section{From averages to individual triangles}\label{sec:transfer}

Let $\Omega$ be the set of $16\cdot15\cdot14=3360$ ordered triples of
distinct labels. A diagram is a directed multigraph with three ordered
marked vertices and at most two auxiliary vertices. At
$p=(a,b,c)\in\Omega$ fix the marked labels to be $a,b,c$. For each
arc $i\to j$ multiply by $Z_{\ell(i),\ell(j)}$, then sum the product
over all assignments $\ell$ of the auxiliary labels. The auxiliary labels vary independently and may equal
any of the marked labels. Each arc whose endpoints receive the same
label $i$ contributes $Z_{ii}=q$.

\paragraph{A running example.}
Take one auxiliary vertex $k$, leave $c$ isolated, and put three
parallel arcs on each side of the directed cycle
$a\to b\to k\to a$. The value of this diagram is
\begin{equation}\label{eq:phi}
          \Phi_{ab}=\sum_k (Z_{ab}Z_{bk}Z_{ka})^3 .
\end{equation}
For $k=a$ or $b$ the product inside the cube is $q$.
The other fourteen terms encode the cubic moment in
\eqref{eq:weights}. We will use this row first to recover the edge
weight and then to illustrate the graph reduction.

The \emph{charge} of a vertex is its outdegree minus its indegree.
We require each auxiliary vertex to have charge zero. Diagrams with the same triple $h$ of marked
charges form a \emph{charge block}. Rephasing the input multiplies all
diagram values of a fixed charge at $p$ by the same unit scalar.
For each block we put the diagram values in a column $f_h(p)$ and set
\begin{equation}\label{eq:grams}
 F_h=\big(f_h(p)\big)_{p\in\Omega},\qquad C_h=\Rea(F_hF_h^\dagger).
\end{equation}
The real part is taken entrywise. This is a version of the
connection matrix construction for labelled graphs
\cite{fls}. Here the labels at the marks must be distinct, and
reversing the arcs of one diagram implements complex conjugation. Each $C_h$ is independent of the
choice of unit representatives, even if the choice varies with $p$.
It is positive semidefinite over $\R$, since
$u^\T C_h u=\sum_p|u^\T f_h(p)|^2$ for real $u$.

\subsection{The two lists used for recovery}

The diagrams have at most eleven arcs, no loops and at most one
direction on each unordered pair of vertices. For a single auxiliary
vertex the common in- and outdegree ranges from three to five. With
two auxiliary vertices the common degree of each is three or four,
and one to three arcs go from the first to the second. All remaining
arcs meet the marked vertices. We use the blocks in
Table~\ref{tab:sizes}. In this section we need only the neutral block
$h=(0,0,0)$ and the block $h=(1,0,-1)$, with 242 and 222 rows.
We keep the order of the auxiliary vertices and distinguish a diagram
from its reverse. The arrays \texttt{neutral} and \texttt{charged} in
\modu{AnchorData} specify the lists in the coordinates below. For
the argument it suffices to exhibit lists with the stated properties.

\begin{lemma}[Gram identity]\label{lem:gram}
For every SIC in dimension four,
$C_h=C_h\refc$ for all twelve blocks of Table~\ref{tab:sizes}.
\end{lemma}

We prove Lemma~\ref{lem:gram} in Sections~\ref{sec:graphs}
and~\ref{sec:sep}. For now we derive its consequences. To compare the
values of different charges at $p=(a,b,c)$, fix the phases using the
first mark. Put $\gamma_a=1$, $\gamma_i=Z_{ai}$ for $i\ne a$, and
replace each $Z_{ij}$ by
\[
  Z^{(a)}_{ij}=\gamma_i Z_{ij}\overline{\gamma_j}.
\]
Thus $Z^{(a)}_{ab}=Z^{(a)}_{ca}=1$, while
$Z^{(a)}_{bc}=\tau_{abc}$. The resulting matrix is invariant under
rephasing the original vectors. Write $f_0,f_2$ for the neutral and
charged lists evaluated in these coordinates, and put
$f_1(a,b,c)=f_2(a,c,b)$. The corresponding charge for $f_1$ is
$(1,-1,0)$. Its Gram identity follows by permuting the columns.

For the reference columns take the seventy triples $p_r$
\[
 (0,b,c),\qquad b\in\{1,4,5,6,7\},\qquad c\notin\{0,b\},
\]
in lexicographic order. Let $V_j$ have columns $f_j\refc(p_r)$ for
$j=0,1,2$. By Lemma~\ref{lem:action} a Weyl translation moves the
first mark to $0$. A power of $R$ then moves the second to one of
the five indicated positions while fixing $0$. Since the first-mark
convention removes the phases of the line representatives, every
reference column appears in $V_j$. The same holds for the conjugates
of the columns, by the last assertion of Lemma~\ref{lem:action}.

\begin{lemma}\label{lem:expand}
Assume the Gram identity. For every $p\in\Omega$ and $0\le j\le2$
there is $u_j\in\C^{70}$ with $f_j(p)=V_j u_j$.
\end{lemma}
\begin{proof}
Let $d^\T$ be a complex row annihilating $V_j$. For any complex
matrix $F$ with columns $f(p)$,
\[
 \sum_p\big(|d^\T f(p)|^2+|d^\T\overline{f(p)}|^2\big)
       =2d^\T\Rea(FF^\dagger)\bar d .
\]
The left side vanishes for the reference, because both sets of columns
are covered. Gram equality makes it vanish on the input. Each term is
nonnegative, so $d^\T f_j(p)=0$ for every $p$. This proves the
assertion by linear duality.
\end{proof}

\subsection{Multiplication around a triangle}

Use $f_3=f_0$ and $V_3=V_0$. Multiplying diagram values successively
by the arcs $a\to b$, $b\to c$, $c\to a$ changes the charge in the
order
\[
  (0,0,0)\longrightarrow(1,-1,0)\longrightarrow
        (1,0,-1)\longrightarrow(0,0,0).
\]
Each step needs only some of the rows. Opposite arcs between distinct
marks cancel. We make no such cancellation at an auxiliary vertex.

\begin{certificate}[Three row selections]\label{cert:joins}
For $j=0,1,2$ there are selections $L_j$ of seventy rows at step $j$
and $R_j$ of seventy rows at step $j+1$ such that $L_j V_j$ is
invertible and
\begin{equation}\label{eq:joins}
 R_j f_{j+1}(p)=s_j(p)L_j f_j(p),\qquad
       (s_0,s_1,s_2)=(1,\tau_{abc},1).
\end{equation}
\end{certificate}

\begin{proof}[Verification]
In the first-mark convention each row records its auxiliary arcs and the
signed multiplicity of the arc $b\to c$. The two other boundary arcs
contribute 1. Thus the first and last selections match identical
rows, and the middle selection increments the signed multiplicity by
one. The three pairs of index lists are \texttt{join0},
\texttt{join1} and \texttt{join2} in \modu{AnchorData}.
They can be checked separately. No diagram has to survive all three
multiplications.

For the rank test, entries of $Z\refc$ belong to
$\mathbb Z[q,t,\ii,1/4]$, as follows from $q/(5+q)=(q-1)/4$.
We reduce modulo 181 by sending
$(q,t,\ii)$ to $(27,36,19)$ in $\Fp$.
The images satisfy the three defining quadratic
relations. These relations give the full power basis since $2+q$ has
norm $-1$ in $\Q(q)$ and the field $\Q(q,t)$ is real.
For each of the three source matrices, the stored left inverse $B$
satisfies $BA=I$ for the reduction $A$ of the original matrix.
If a common factor $d=4^m$ clears the denominators, the reduced
matrix becomes $dA$ and its left inverse becomes $d^{-1}B$.
Since $4$ is a unit modulo 181, each source matrix has nonzero
determinant over $\C$. The reduction and lifting argument are given in
\modu{AnchorReduce} and \modu{AnchorRank}, with the three instances
in \modu{AnchorRecovery}.
\end{proof}

\begin{proposition}\label{prop:transfer}
For each $p$ there is an expansion $f_0(p)=V_0u$ supported on
reference triples $p_r$ with $\tau\refc(p_r)=\tau(p)$.
\end{proposition}
\begin{proof}
Take the expansions of Lemma~\ref{lem:expand} and put $u_3=u_0$.
On the reference, \eqref{eq:joins} reads
$R_j V_{j+1}=L_j V_j\diag_r(s_j\refc(p_r))$.
Inserting the expansions on the input and cancelling $L_jV_j$ gives
\[
        \diag_r(s_j\refc(p_r))u_{j+1}=s_j(p)u_j .
\]
The outer two identities give $u_0=u_1$ and $u_2=u_0$. The middle
one gives $(\tau\refc(p_r)-\tau(p))(u_0)_r=0$ for every $r$.
\end{proof}

\section{The edge equations for an arbitrary input}\label{sec:end}

Return to the diagram in \eqref{eq:phi}. It is neutral, as is the
empty diagram whose value is 1. Reversing the cycle gives the
row $\Phi_{ba}=\overline{\Phi_{ab}}$. In the order of the neutral list,
starting at zero, we have
\[
\begin{array}{c|ccccc}
 \text{row}&3&20&59&39&40\\ \hline
 \text{value}&1&\Phi_{ab}&\Phi_{ba}&\Phi_{bc}&\Phi_{cb}
\end{array}
\]
as recorded in \modu{AnchorPositions} and \modu{AnchorData}.
In particular the edge weight lies in the real span of three rows,
\begin{equation}\label{eq:row}
       w_{ab}=8q-12-\tfrac18(\Phi_{ab}+\Phi_{ba}).
\end{equation}
Indeed, the two endpoints in $\Phi_{ab}$ contribute $2q^3$.
For the remaining labels use
$\Rea(\tau_{abk}^3)=4x_{abk}^3-3x_{abk}$ and \eqref{eq:lists}.

\begin{proof}[Proof of Theorem~\ref{thm:main} given Lemma~\ref{lem:gram}]
The angle was determined in Lemma~\ref{lem:moments}. Fix one triple
$p=(a,b,c)$ and apply \eqref{eq:row} and its $bc$ analogue to
Proposition~\ref{prop:transfer}. Both weights are combinations of
reference weights with the same coefficients, supported where the
real part of the triangle product equals $x_{abc}$. Consequently
\[
 P(x_{abc})(w_{ab}-x_{abc}w_{bc})
 =\sum_r u_r P(x_r\refc)
      \big(w_{a_rb_r}\refc-x_r\refc w_{b_rc_r}\refc\big)=0 ,
\]
where $p_r=(a_r,b_r,c_r)$ and $x_r\refc=\Rea\tau\refc(p_r)$.
The last equality uses \eqref{eq:referenceweights}. The expansion is
allowed to depend on $p$.

Pairing the weight row with the constant row in the neutral Gram
identity gives
\[
   14\sum_a\sum_{b\ne a}w_{ab}
   =14\sum_a\sum_{b\ne a}w_{ab}\refc
   =14\cdot16\cdot9(q-2)>0 .
\]
The factor 14 counts choices of the third label. We have obtained a
nonzero solution of \eqref{eq:edge}. Proposition~\ref{prop:edges}
supplies a positive quartet, and Proposition~\ref{prop:quartet}
identifies the whole configuration.
\end{proof}

\begin{proof}[Proof of Corollary~\ref{cor:wh}]
Conjugate the two operators of Lemma~\ref{lem:action} by the unitary
of Theorem~\ref{thm:main}, using $U^\dagger XU$ and $U^\dagger YU$
on the input lines.
\end{proof}

\section{A common space of graph sums}\label{sec:graphs}

We now prove the Gram identity. Write $\Delta_h=C_h-C_h\refc$.
The two matrices used in Section~\ref{sec:transfer} belong to a larger
family. Adding ten more blocks increases the number of positivity
constraints while many of the same graph sums occur in different
blocks. The first two lists in Table~\ref{tab:sizes} are exactly those
of Certificate~\ref{cert:joins}. We keep the graph coordinates common
to all twelve lists.

\begin{table}[htbp]
\centering
\caption{The twelve diagram lists in certificate order. Here $n$ counts
rows, $r$ is the real rank of the reference Gram matrix, $k=n-r$
counts the diagonal measurements, and $m$ bounds the coefficient norm
in \eqref{eq:coeff}. Read down the left half first.}
\label{tab:sizes}
\small\setlength{\tabcolsep}{6pt}
\begin{tabular}{@{}crrrr@{\qquad}crrrr@{}}
\toprule
$h$ & $n$ & $r$ & $k$ & $m$ & $h$ & $n$ & $r$ & $k$ & $m$\\
\cmidrule(r){1-5}\cmidrule(l){6-10}
$(0,0,0)$  &242&70&172&341&$(3,0,-3)$&99&70&29&32\\
$(1,0,-1)$ &222&70&152&116&$(3,1,-4)$&79&70&9&22\\
$(1,1,-2)$ &176&70&106&31 &$(3,2,-5)$&58&57&1&7\\
$(2,0,-2)$ &156&70&86&109 &$(4,0,-4)$&68&58&10&18\\
$(2,1,-3)$ &121&70&51&23  &$(4,1,-5)$&51&48&3&8\\
$(2,2,-4)$ &84&70&14&7    &$(5,0,-5)$&44&40&4&8\\
\bottomrule
\end{tabular}
\end{table}

\subsection{Forgetting the marks}

To compute a Gram entry, glue the two diagrams along the three marked
vertices, reversing all arcs of the second diagram. Keep their auxiliary
vertices separate. The result is balanced at every vertex because the
marked charges agree. The phases at the first mark cancel in the
product, so we may use the original entries of $Z$. Cancel pairs of
opposite arcs between marked vertices while their labels are still
known to be distinct. For the remaining product use the indicator
\begin{equation}\label{eq:ie}
    1-[a=b]-[a=c]-[b=c]+2[a=b=c].
\end{equation}
This writes the sum as a combination of five unrestricted sums on at
most seven vertices.

For any directed multigraph $E$ with $d$ arcs put
\[
  H_E(G)=\sum_\ell\prod_{i\to j\text{ in } E}G_{\ell(i),\ell(j)},
 \qquad
  D_E=5^{\lfloor d/2\rfloor}\Rea\big(H_E(G)-H_E(G\refc)\big).
\]
Here $\ell$ ranges over every map of its vertices to the sixteen labels,
and arcs are counted with multiplicity. For a graph of length $d$
after the initial cancellations, a term in \eqref{eq:ie} contributes
its signed coefficient times $q^{d\bmod 2}D_E$ before deleting loops.
If deleting loops leaves $e$ edges, the scale of $D_E$ must be
adjusted by $5^{\lfloor d/2\rfloor-\lfloor e/2\rfloor}$. This accounts
for the diagonal entries of $Z$ created by identifications.

Relabelling vertices or reversing every arc preserves $D_E$. The
following reductions on $H_E$ induce linear identities for $D_E$
after rescaling.
\begin{enumerate}
\item A loop contributes 1, and an isolated vertex contributes 16.
\item After removing loops, a vertex with one incoming and one outgoing
arc contracts to a single arc with factor 4 by $G^2=4G$.
At a vertex with two of each,
\eqref{eq:tensor} gives the two pairings of incoming with outgoing arcs,
each with factor $4/5$. Both contributions count even if they agree.
\item If $m$ pairs of opposite arcs join $i,j$, remove the pairs to
obtain $E'$. The unrestricted sum is
\[
 H_E=5^{-m}H_{E'}+(1-5^{-m})H_{E'/(i=j)}.
\]
Indeed their product is $5^{-m}$ for unequal labels and 1 for equal
labels. The second term is essential when an auxiliary label coincides
with a marked one.
\end{enumerate}
A nonempty balanced graph to which none of these reductions applies
has at least three vertices, each of outdegree at least three.
In particular $D_E=0$ for balanced graphs with fewer than nine arcs.

\paragraph{The cubic row paired with the constant row.}
Let $E$ be the directed triangle in \eqref{eq:phi}, with each arc
repeated three times and the isolated vertex $c$ omitted. Write
$\Delta_0$ for the neutral block. The five terms of \eqref{eq:ie},
in order, give
\begin{equation}\label{eq:example}
 (\Delta_0)_{20,3}
   =q\big(16D_E-0-D_E-D_E+2\cdot0\big)=14qD_E .
\end{equation}
Indeed, $c$ initially has sixteen choices. Identifying it with $a$
or $b$ leaves one copy of $E$. In the terms with $a=b$ the product
is $(Z_{aa}Z_{ak}Z_{ka})^3$, which depends only on whether $k=a$.
Its contribution cancels upon subtracting the reference value.
Finally $q^9=q\,5^4$, which explains the factor outside the brackets.
Equivalently, for $a\ne b$ the unused mark $c$ has fourteen choices.

\subsection{Relations from rank four}

Take two lists of five vertices $(i_s)$ and $(j_s)$, and a fixed
multiset of arcs $E$. Define $E_\pi$ by adjoining the five arcs
$i_s\to j_{\pi(s)}$. For each labelling the corresponding five by
five minor of $G$ vanishes. Multiply by the product for $E$, sum over
all labellings, and subtract the reference identity. All terms have
the same initial length, so
\begin{equation}\label{eq:minors}
     \sum_{\pi\in S_5}\operatorname{sgn}(\pi)D_{E_\pi}=0 .
\end{equation}
These equations remain valid with coincident labels.

\begin{certificate}[Simultaneous reduction]\label{cert:common}
For the diagram lists of Table~\ref{tab:sizes} there are fixed linear
maps $M_h\colon\R^{539}\to\R^{n_h\times n_h}$ such that for every
input there exists a \emph{single} $w\in\R^{539}$ satisfying
\begin{equation}\label{eq:common}
                     \Delta_h=M_h(w)\qquad\text{for all }h.
\end{equation}
Each entry of $M_h$ is a rational linear form times $1$ or $q$.
\end{certificate}

\begin{proof}[Verification]
We describe the finite identities checked in \modu{ReplaySpan}.
The lists are encoded in \modu{AnchorBlocks}, with the first two
imported from \modu{AnchorData}. Let $z$ be the column of graph
differences indexed by the retained graphs. Each node in the graph
table supplies a row acting on $z$. A leaf gives zero or a dictionary
coordinate multiplied by $16^e$ for $e$ extra isolated vertices. At an internal node the checker verifies the graph
operation, including any permutation or reversal, and the corresponding
row equality. Induction over the 1,090,840 nodes therefore interprets
all the recorded rows. The five terms of \eqref{eq:ie} and the degree
factors give the rows for the Gram entries. Each entry of the twelve blocks is read from a common table of
11,792 queries, with the factor $1$ or $q$ determined by the parity
of the length.

For each selected minor the checker matches the 120 terms of
\eqref{eq:minors} before summing with their signs. Of 8,194 initial
slots, 6,645 contain selected minors and the others give zero rows.
For each of 9,743 further rows $L_j$ the certificate gives integers
$m_j>0$ and $a_{ji}$ such that
\[
             m_j L_j+\sum_{i<j}a_{ji}L_i=0.
\]
Thus every $L_j$ vanishes on $z$. For each requested row $R$ the
certificate gives an integer $d>0$ and a row $b$ with $dR-bP_0$
in the rational span of the vanishing rows, where $P_0$ selects the
same 541 graph coordinates throughout. Consequently $Rz=bP_0z/d$.
The coefficient columns indexed by $(245,539)$ and $(256,540)$
coincide within each pair, using indices starting at zero. Summing
the two coordinates in each pair produces $w$ in \eqref{eq:common}.
For \eqref{eq:example} the dictionary already contains $E$ up to
relabelling and reversal. Its difference $D_E$ is the first coordinate
$w_0$. Thus the readout for this entry is simply $14qw_0$.
Appendix~\ref{app:query} follows this entry through the stored data.
Appendix~\ref{app:worked} gives an entry for which a determinant
eliminates a graph coordinate. Only an upper bound on the number
of parameters is needed.

The row tests use exact integer arithmetic. A signed row $(b_j)$
is encoded by
$\sum_j b_j (2^{62})^j$. The checker propagates a bound on the sum
of absolute coefficients. If the encoded difference vanishes and
this bound is below $2^{62}$, reduction modulo $2^{62}$ forces
$b_0=0$. Division and induction give every other coefficient.
The signed arithmetic and the row derivations are implemented in
\modu{ReplayLinearDigits} and \modu{ReplayLinearDerive}.
\end{proof}

\section{Positivity on the reference kernels}\label{sec:sep}

Consider first the following exact model. Suppose that a column of
measurements $p=Ax$ has nonnegative entries and that
\[
                  A^\T\one=0,\qquad BA=I .
\]
Then $\one^\T p=0$ forces every entry of $p$ to vanish, and $x=Bp=0$.
The two identities have different roles. The first rules out a
positive sum, while the second prevents a nonzero parameter from
escaping all the measurements.

We obtain nonnegative measurements by testing $C_h$ on vectors in
$\ker C_h\refc$. The reference term disappears, so these measurements
are linear in the common parameters. We use $k$ tests per block as in
Table~\ref{tab:sizes}, for a total of 637. We first
correct approximate kernel vectors
to exact ones. We then bound the negative part of the approximate
measurements and allow small errors in both identities above.
Lemma~\ref{lem:zero} gives the resulting strict inequality.
For an application of exact semidefinite bounds to optimality of
spherical codes, see Cohn, de Laat and Leijenhorst \cite{cohn}.

\subsection{Exact directions from approximate ones}

Write $\norm{\cdot}_F$ for the Frobenius norm. In each block form
$W_h$ by stacking the transposes of the real and imaginary parts of
the seventy reference columns evaluated with the original $Z\refc$.
Returning from the first-mark convention to the original phases just
rotates the pair of real and imaginary rows for each representative.
Thus
\[
           \ker C_h\refc=\ker W_h \quad\text{over }\R .
\]
Indeed the quadratic form is the sum of squared absolute values in
\eqref{eq:grams}, and the reference triples cover all the columns in
the first-mark coordinates. Fix a positive diagonal matrix $D_h$ of
powers of two from the certificate. Temporarily omit $h$.
Choose $r$ rows of $WD$ to form $N$ and let $E$ insert $r$ coordinates
in distinct pivot positions of $\R^n$. We use an $r\times r$ matrix
$X$ and an $n\times k$ matrix $Y$.

\begin{certificate}[Reference bounds]\label{cert:pivot}
For the data of each block, with $r$ as in Table~\ref{tab:sizes},
\begin{equation}\label{eq:pivot}
 \rank W\le r,\qquad
 \norm{XNE-I}_F\le\tfrac12,\qquad
 \norm{XNY}_F\le 2^{-26},\qquad \norm{Y}_F\le40 .
\end{equation}
\end{certificate}

\begin{proof}[Verification]
For the first eight blocks, take the seventy representative columns
in the first-mark convention. Each column's conjugate also occurs
among these columns. Their real and imaginary parts are in the real span
of the seventy vectors $\Rea v+\ima v$, by adding and subtracting the
two expressions for $v$ and $\bar v$. This proves the upper bound 70.
For the last four blocks the certificate exhibits $k$ vectors
in $\mathbb Z[q]^n$ killed by $W$. Their restrictions to $k$ selected
coordinates form a diagonal matrix with nonzero diagonal, proving
independence. These four tests use the first-mark convention and
the basis $1,q,t,qt$ for the real and imaginary parts after multiplication
by $4^{11}$. The rotations described above preserve the real kernel.
See \modu{AnchorRankTables} and \modu{AnchorUpper}.
For the pivot estimates the stored dyadic matrices $X,Y$ have
denominators $2^{42},2^{40}$. Rounding the three irrational basis elements as in
Appendix~\ref{app:pivot} gives a matrix $N_0$ with
\[
 \norm{N-N_0}_F\le 2^{-80},\quad \norm X_F\le2^{20},\quad
 \norm{XN_0E-I}_F\le1/4,\quad \norm{XN_0Y}_F\le 2^{-27}.
\]
The two additional errors are at most $2^{-60}$ and $40\cdot2^{-60}$,
respectively. The deduction from these finite comparisons is proved
in \modu{AnchorCorrection}.
\end{proof}

Define
\[
                K=Y-E(XNE)^{-1}XNY .
\]
The inverse exists and has operator norm at most 2 by
\eqref{eq:pivot}. In particular $N$ has rank $r$ and the same row
space as $WD$. Since $XNE$ is invertible, so is $X$. Thus $XNK=0$
implies $WDK=0$, and we have
\begin{equation}\label{eq:correct}
        C\refc DK=0,\qquad \norm{K-Y}_F\le 2^{-25}.
\end{equation}
We test positivity on the exact columns of $DK$. They need not
form a basis of the kernel.

\subsection{The finite comparison}

Use the maps $M_h$ of \eqref{eq:common} with the coefficients of
Appendix~\ref{app:query}. Let $T$ be the $539\times539$ matrix in the
certificate, with dyadic entries of denominator $2^{96}$. We will
deduce its invertibility. Define
\[
 H_h(x)=D_h M_h(Tx)D_h,\qquad
 p_{hi}(x)=\big(K_h^\T H_h(x) K_h\big)_{ii}.
\]
For $e_a$ the standard coordinate vectors, form the $637\times539$
matrix $A'$ with entries
$A'_{(h,i),a}=(Y_h^\T H_h(e_a)Y_h)_{ii}$.

\begin{certificate}[Diagonal estimates]\label{cert:diag}
The bounds $m_h$ of Table~\ref{tab:sizes} satisfy
\begin{equation}\label{eq:coeff}
                 \sum_a\norm{H_h(e_a)}_F^2\le m_h^2 .
\end{equation}
There are dyadic matrices $A$ of the size of $A'$ and $B$ of the
transposed size such that
\begin{align}
  \max_{j,a}|A_{ja}-A'_{ja}|&\le2^{-31},&
  \norm{A^\T\one}_2&\le 1/900,\label{eq:near}\\
  \max_j\norm{Be_j}_2&\le165,&
  \norm{BA-I}_F&\le1/8 .\label{eq:inverse}
\end{align}
\end{certificate}

\begin{proof}[Verification]
The coefficient bound is obtained by summing the squared norms of
the scaled rational rows, including both halves of each matrix.
The squared radical factors are integers. The bounds are checked in
\modu{AnchorAllNorms} and \modu{AnchorScaleSpecific}.
For $A_0=2^{32}A$ and $B_0=2^{32}B$ the column tests in
\modu{AnchorDiagDigits} are integer comparisons after squaring.
Every entry of $B_0 A_0-2^{64}I$ has absolute value at most
$2^{50}$ by \modu{AnchorDiagLeft} and \modu{AnchorDiagProduct}. Thus the Frobenius norm
in \eqref{eq:inverse} is at most $539/2^{14}<1/8$.

For the comparison with $A'$, truncate each radical $\sqrt p$,
$p=1,5$, to $2^{-80}\lfloor 2^{80}\sqrt p\rfloor$.
The resulting entry, multiplied by $4320\cdot 2^{256}$, is an
integer $J_{ja}$. The factor 4320 clears the row denominators.
The exponent $256=40+40+96+80$ accounts for the two factors $Y_h$,
the parameter change and the radical. For each of the 343,343 entries
the test is
\begin{equation}\label{eq:integer}
 \big|J_{ja}-4320\cdot 2^{224}(A_0)_{ja}\big|
             \le 4320\cdot 2^{223}.
\end{equation}
This allows an error of $2^{-33}$ in the truncated coefficient.
To restore the radical, note that each entry of $H_h(e_a)$ has
one radical factor, with relative truncation error at most $2^{-80}$.
By \eqref{eq:coeff} the Frobenius norm of the resulting error
matrix is at most $m_h2^{-80}$. Thus the error in a quadratic
form on a column of $Y_h$ is at most
$40^2m_h2^{-80}<2^{-33}$. Together the errors are at most $2^{-32}$,
which suffices for \eqref{eq:near}. The proof in \modu{AnchorDiagTrunc} bounds
the same error term by term. The integer tests in
\modu{AnchorMeasureCheck} cover all columns by
\modu{AnchorMeasureRemaining} and \src{measurements/JoinMeasures}{JoinMeasures}.
\end{proof}

\begin{lemma}\label{lem:zero}
If $p_{hi}(x)\ge0$ for every $h,i$, then $x=0$.
\end{lemma}
\begin{proof}
First compare the exact diagonal with $A'x$. For a fixed $h$,
write $K,Y,H$ for $K_h,Y_h,H_h(x)$. Expand
\[
   K^\T H K-Y^\T H Y=(K-Y)^\T H K+Y^\T H(K-Y).
\]
Cauchy--Schwarz over the columns bounds the sum of absolute diagonal
entries by
\[
 (\norm K_F+\norm Y_F)\norm{K-Y}_F\norm H_F
             \le 81\cdot 2^{-25}m_h\norm x_2.
\]
Here we used \eqref{eq:correct} and \eqref{eq:coeff}. Put $y=Ax$.
Since $\sum_h m_h=722$, $\sqrt{539}<24$, and the exact diagonal is
nonnegative, \eqref{eq:near} implies
\[
 \sum_j\max(0,-y_j)
 \le \big(81\cdot2^{-25}\cdot722+637\cdot24\cdot2^{-31}\big)\norm x_2
 <\frac{\norm x_2}{550}
\]
whenever $x\ne0$. But $\norm y_1=\one^\T y+2\sum_j\max(0,-y_j)$.
Using \eqref{eq:near} and \eqref{eq:inverse} we obtain
\[
 \frac78\norm x_2\ \le\ \norm{By}_2\ \le\ 165\norm y_1
 \ \le\ 165\left(\frac1{900}+\frac2{550}\right)\norm x_2 .
\]
The last coefficient is strictly below $7/8$. Hence $x=0$.
\end{proof}

\begin{proof}[Proof of Lemma~\ref{lem:gram}]
If $Tx=0$, all $p_{hi}(x)$ vanish. Lemma~\ref{lem:zero} gives
$x=0$, so $T$ is injective and therefore surjective.
Now take the common parameter $w$ in Certificate~\ref{cert:common}
and choose $x$ with $Tx=w$. For each block, \eqref{eq:correct} gives
\[
 K_h^\T H_h(x)K_h
 =K_h^\T D_h(C_h-C_h\refc)D_h K_h
 =K_h^\T D_h C_h D_h K_h\succeq0 .
\]
Thus all the diagonal measurements are nonnegative. Applying
Lemma~\ref{lem:zero} a second time gives $x=0$, whence
$\Delta_h=0$ for every $h$. This completes the proof of
Theorem~\ref{thm:main}.
\end{proof}

\section{Formal verification and data availability}\label{sec:lean}

The archived release \cite{archive} defines the reference SIC as
\src{Sic4/Example}{Sic4.standard}. Theorem~\ref{thm:main} is
\src{FullClassification}{Sic4.Working.sixteen\_lines}. It takes
sixteen vectors and a real number $c$. Its hypotheses are unit length,
common squared overlap off the diagonal, and nonproportionality of
different vectors. It returns $c=1/5$, a permutation, a single unitary
matrix and a phase for each label. The proof of
\src{FullClassification}{Sic4.Anchor.Replay.completed} supplies the
finite checks used by the classification. Corollary~\ref{cor:wh}
follows by \src{Sic4/ThirdClassification}{Sic4.SIC.IsStandard.weyl}
from the action in \modu{ExampleWeyl}.

The exposition occasionally takes a shorter route. For example,
Lemma~\ref{lem:expand} uses duality, whereas \modu{AnchorGram}
constructs the expansion with a left inverse. The argument in
\modu{AnchorTransport} compares the coefficients, \modu{LinkKernel}
detects the quartet, and \modu{ThirdClassification} identifies the
configuration.

The \archivefile{lean/REPRODUCTION.md}{archived build record} reports a
clean Linux build with Lean~4.24.0 and the dependency revisions in the
Lake manifest. Lake built 487 modules and direct Lean compilation
checked the remaining 2,343 without generating C. The axiom audit
in \src{Audit}{Audit.lean} covered 70,849 local declarations. It
reported only \texttt{propext}, \texttt{Classical.choice} and
\texttt{Quot.sound}. The \archivefile{lean/README.md}{reproduction
guide} uses direct compilation from the start. No numerical solver is
needed to check the proof.

\appendix
\section{Checking the finite certificates}\label{sec:check}

The numerical inputs are the tables in release~1.0.0 \cite{archive}.
The links below point to that version. A reader can extract the
integers from the text files and work with ordinary matrices over
$\Q(q,t,\ii)$. For the graph step one can either check a rational rank
identity (Appendix~\ref{app:span}) or follow the stored integer
combinations (Appendix~\ref{app:elim}).

Matrix indices, block numbers and queries start at zero. References
to graph nodes, dictionary entries and sparse rows in the graph
table start at one. Read the
left half of Table~\ref{tab:sizes} downwards, then the right half.
For a nonnegative integer $z$ write
\[
 [z]_{s,b}=\lfloor z/2^s\rfloor\bmod 2^b .
\]
Thus field $j$ in a sequence of $b$-bit fields is $[z]_{bj,b}$.

\subsection{Three rank tests and five distinguished rows}\label{app:rank}

Use \eqref{eq:array} and the seventy triples in
Section~\ref{sec:transfer}. The arrays in \modu{AnchorData} give
the auxiliary arcs and the signed multiplicity of $b\to c$ after
fixing the first mark. In a triple of signed multiplicities the
positions correspond to $a,b,c$. A positive entry gives arcs from
the mark to the auxiliary vertex. A negative one reverses the arcs,
even when both endpoints have the same label. Evaluate the empty
auxiliary part as 1, a
single auxiliary vertex by a sum over sixteen labels, and a pair
by a sum over all $16^2$ ordered assignments. In particular, two
equal auxiliary labels are allowed. A two-vertex record also gives
the multiplicity from the first auxiliary vertex to the second.
Check the five rows in
Section~\ref{sec:end} by matching arc multiplicities.

For each of \texttt{join0}, \texttt{join1} and \texttt{join2}, read
the two lists of seventy indices in parallel. For $f_1$ exchange
the last two entries in each signed triple and negate the signed
multiplicity of $b\to c$. Keep the arcs between auxiliary vertices
unchanged. Check each pair in \eqref{eq:joins} by matching these
records, adding one to the source multiplicity of $b\to c$ at step 1.
Form conjugates by reversing arcs before reducing modulo 181. Evaluate
the source rows on the seventy triples modulo 181, with
$(q,t,\ii)=(27,36,19)$, and check rank 70 by elimination.
Alternatively use \modu{AnchorMinors}. In the notation of
\modu{AnchorRankPacked}, the $j$th field in an inverse row is its
$j$th entry, while field $69-j$ of a source column gives entry $j$.
The fields have width 22. Compare the decoded columns with the
source evaluations and check $BA=I$ over $\Fp$ before any rescaling,
as in \modu{AnchorEvaluation} and \modu{AnchorReduce}. One may also
omit the index lists and take all source rows having a match at
each step. Column rank 70 in each of these three tests suffices.

\subsection{From one diagram to a parameter}\label{app:query}

Number the lists in \modu{AnchorBlocks} from 0 to 11.
In \modu{AnchorQueryRows}, let $z$ be word $i$ of the corresponding
list \texttt{selectors0} through \texttt{selectors11}. Entry $(i,j)$
uses query $\chi=[z]_{14j,14}$. Concatenate the \texttt{group} lists
preceding the definition of \texttt{rowNumber}. The hexadecimal word
$u$ at index $\chi$ encodes the linear form
\[
 \frac{\sqrt p}{d}\sum_{\ell=0}^{m-1} c_\ell w_{a_\ell},\qquad
 p=1+4[u]_{0,1},\quad d=1+[u]_{1,13},\quad m=[u]_{14,8}.
\]
With $s=22+49\ell$, the coordinate is $a_\ell=[u]_{s,10}$ and
$c_\ell=[u]_{s+10,39}-2^{38}$. Require $a_\ell<539$ and add repeated
coordinates. Write $U_\chi$ for the rational row including $1/d$
but omitting $\sqrt p$.

For entry $(20,3)$ of block 0, field 3 of word 20 gives query 10. Its word
$\mathtt{0x400000000e00004001}$ gives $p=5$, $d=m=1$, $a_0=0$ and
$c_0=14$. On the graph side, dictionary entry 1 represents the
tripled triangle $E$ of \eqref{eq:example} up to reversal and
relabelling. The raw row for query 10 in \modu{ReplayLinearRows}
has just the coefficient 14 at that dictionary entry. The five
node addresses are $62,10,64,10,12$. Their coefficients there are
$16,1,0,1,0$, respectively. The stored diagram interchanges the roles
of $b$ and $c$ in \eqref{eq:example}, so the zero among the three
pair identifications is now the middle one. The first retained
coordinate is $D_E$ and neither merger affects it. We recover
$14qw_0$ without using a minor.

\subsection{One rank test for all twelve blocks}\label{app:span}

For Certificate~\ref{cert:common} one must find a single $w$ that
works for every entry. The following test uses the diagram lists,
the selectors and coefficients of Appendix~\ref{app:query}, and
the graphs defining the selected minors. It dispenses with the
elimination history.

\paragraph{Constructing the rows.}
Recover the arcs between the marks from the first-mark records.
Let $y_b,y_c$ be the total signed multiplicities from $b,c$ to the
auxiliary vertices, and let $r$ be the signed multiplicity from $b$
to $c$. The charges at $b,c$ give the signed multiplicities in
the order $ab,ac,bc$ as
\[
             (y_b+r-h_b,\ y_c-r-h_c,\ r).
\]
For \eqref{eq:phi} this gives $(3,0,0)$. When gluing, subtract the
second boundary triple from the first, reverse the second set of
auxiliary arcs and keep the two sets of auxiliary vertices disjoint.

For each ordered pair in every block, check that this graph agrees
with the selected query up to permutations within the marked and
auxiliary sets and possible reversal of all arcs. For length $d'$
after boundary cancellation, require $p=5^{d'\bmod 2}$. The factor
$\sqrt p$ is now common to both sides of the comparison and may be
dropped. Use \eqref{eq:ie} to form the query row $Q_\chi$ on a common
column $z$ of graph differences, keeping loops created by identification.
Form the rows of $L$ from the signed sums \eqref{eq:minors} on this
same column. Thus $Lz=0$ for every input. One may reduce each graph
by Section~\ref{sec:graphs} or keep intermediate graphs as variables
and add their reduction equations to $L$. Appendix~\ref{app:roots}
specifies the original graphs and endpoints.

\paragraph{The test.}
Stack the $Q_\chi$ in query order to form $Q$, and stack the
$U_\chi$ of Appendix~\ref{app:query} in the same order to form $U$.
It suffices to check the following equality of ranks over $\Q$.
\begin{equation}\label{eq:spanrank}
  \rank\begin{pmatrix}U&Q\\0&L\end{pmatrix}
       =\rank U+\rank L .
\end{equation}
Indeed, on the image of the block matrix consider the projection
$(Uw+Qz,Lz)\mapsto Lz$. Its image is $\operatorname{im}L$ and its
kernel is $(\operatorname{im}U+Q(\ker L))\times\{0\}$. By rank--nullity,
\eqref{eq:spanrank}
is equivalent to $Q(\ker L)\subseteq\operatorname{im}U$. Ranks of
rational matrices are unchanged over $\R$, so for the actual graph
column one obtains $Qz=Uw$ for a single real $w$. Restoring each
factor $\sqrt p$ gives \eqref{eq:common}.

This is an alternative verification criterion. The archived proof
certifies the inclusion by exhibiting the coordinates of $w$ and
integer row identities, as described in Appendix~\ref{app:elim}.

\subsection{Reference ranks and pivot estimates}\label{app:pivot}

Form $W$ in the original phases of \eqref{eq:array}. Rows 0--69 give
real parts and rows 70--139 imaginary parts in the same triple order.
The files linked from \modu{AnchorRawTables} give one word per diagram.
Read eight
40-bit fields per representative and subtract $2^{39}$ from each.
Check the first four against the coefficients of $1,q,t,qt$ in
the real part scaled by $4^{11}$, and the next four against the
scaled imaginary part. For the last four ranks use first-mark
coordinates to check the relations of \modu{AnchorRankTables}.
The vectors and coordinate indices are in
\modu{AnchorUpper32}, \modu{AnchorUpper40}, \modu{AnchorUpper41}
and \modu{AnchorUpper50}. For $(3,2,-5)$ use \texttt{w32} and
\texttt{p32}. A pair $(a,b)$ denotes $a+bq$.

In \modu{AnchorPivotData}, the 8-bit fields of \texttt{rowCode}
select the rows of $WD$ forming $N$, and those of \texttt{pivCode}
give the coordinates for $E$. Field $i$ of \texttt{shiftCode} has
width 5 and gives $s_i$ with $D_{ii}=2^{s_i}$, $0\le s_i\le16$.
Check that the row indices and pivot positions are in range and
distinct within each list.
For Table~\ref{tab:decode}, subtract the bias, then divide by the
denominator. Use successive fields along the indicated row or column.

\begin{table}[htbp]
\centering
\caption{Decoding the dyadic matrices of Section~\ref{sec:sep}.}
\label{tab:decode}
\small
\begin{tabular}{@{}llcrrr@{}}
\toprule
Source & Field & Matrix & Bits & Bias & Denominator\\
\midrule
\modu{AnchorPivotData} & \texttt{xCode} (row) & $X$ & 49 & $2^{48}$ & $2^{42}$\\
\modu{AnchorPivotData} & \texttt{yCode} (row) & $Y$ & 41 & $2^{40}$ & $2^{40}$\\
\modu{AnchorParameters} & \texttt{changeRows} (row) & $T$ & 99 & $2^{98}$ & $2^{96}$\\
\modu{AnchorDiagDigitsDataA} & \texttt{aRow} (row) & $A$ & 96 & $2^{40}$ & $2^{32}$\\
\modu{AnchorDiagDigitsDataB} & \texttt{bCol} (column) & $B$ & 96 & $2^{40}$ & $2^{32}$\\
\bottomrule
\end{tabular}
\end{table}

Let $Q_*,U_*,V_*$ be the integers \texttt{q160}, \texttt{t160} and
\texttt{qt160} of \modu{AnchorCorrectionTrunc}. Dividing them by
$2^{160}$ approximates $q,t,qt$ respectively, each to within $2^{-160}$.
The bounds can be checked by squaring positive endpoints, using
$q^2=5$ and $t^2=2+q$. If $4^{11}W_{\ell i}=a+bq+ct+dqt$
and $\ell$ is the row chosen at $u$, set
\[
       (N_0)_{ui}=D_{ii}\frac{2^{160}a+bQ_*+cU_*+dV_*}{2^{182}} .
\]
Even the bound $2^{63}$ on $|b|,|c|,|d|$ gives entry error at most
$3\cdot2^{16+63-160-22}<2^{-90}$. There are fewer than $2^{20}$
entries, giving the required Frobenius error $2^{-80}$.
Verify the remaining norm bounds of Certificate~\ref{cert:pivot}
by summing squares after clearing denominators.

\subsection{Diagonal measurements}\label{app:diag}

The index of column $i$ of $Y_h$ is $i$ plus the block offset in
\modu{AnchorDiagIndex},
\[
       0,\ 172,\ 324,\ 430,\ 516,\ 567,\ 581,\ 610,\ 619,\ 620,\ 630,\ 633 .
\]
For each coordinate $a$ apply the forms of Appendix~\ref{app:query}
to column $a$ of $T$, and scale entry $(i,j)$ by $D_{ii}D_{jj}$.
This produces $H_h(e_a)$. For example, the entry in
\eqref{eq:example} becomes $14q D_{20,20}D_{3,3}T_{0a}$.
In \eqref{eq:coeff} sum the squares over all ordered pairs of
indices, counting each diagonal entry once. Check that the row
denominators divide 4320. For each column of $Y_h$ form the
quadratic expression with the truncated radicals. Multiply it by
$4320\cdot2^{256}$ and compare the resulting integer with the
scaled entry of $A_0=2^{32}A$ as in \eqref{eq:integer}.
Finally test the column sums of
$A$, the column norms of $B$ and the residual $BA-I$ as in
Certificate~\ref{cert:diag}. These tests suffice for
Lemma~\ref{lem:zero}.

The \archivefile{checks/anchors/diagonal.py}{diagonal checker} tests
all 343,343 inequalities \eqref{eq:integer}. A
\archivefile{checks/README.md}{separate verifier} uses the full
compressed matrices for a different separation test. The
\archivefile{proofs/diagonal-certificate.md}{certificate notes}
specify the comparisons used in Lean.

\section{Reading the graph certificate}\label{sec:records}

Appendix~\ref{app:roots} supplies the graphs for the rank test
\eqref{eq:spanrank}. For the archived derivation follow each graph to
its row (Appendix~\ref{app:nodes}), then check the integer identities
(Appendix~\ref{app:elim}). Appendix~\ref{app:worked} works out one query.

\subsection{The query and determinant graphs}\label{app:roots}

The data files are text. Read the hexadecimal literals of each named
list in file order, concatenating consecutive groups in increasing
order of their numerical suffixes. When each literal holds $s$ records
of width $b$, record $j$ is the field
$[z]_{b(j\bmod s),b}$ of literal $\lfloor j/s\rfloor$. Leading zeros
in a literal are implicit. Table~\ref{tab:streams} lists the packed
arrays. An arc occupies six bits, source first, three bits per endpoint.
For $n$ vertices reduce the two endpoint labels modulo $n$.

\begin{table}[htbp]
\centering\small
\caption{Graph tables in release 1.0.0. The dictionary and row arrays
reserve record 0. The node with address $i$ occupies record $i-1$.}
\label{tab:streams}
\begin{tabular}{@{}lrrl@{}}
\toprule
Source & Bits $b$ & Count $s$ & Record $j$\\
\midrule
\modu{ReplayPositions}  &14&128&Minor number plus one, or zero\\
\modu{ReplayMinorShape} &168&96&Base graph\\
\modu{ReplayTipIndex}   &5&256&Endpoint type, before \texttt{descriptor}\\
\modu{ReplayMinorLinks} &40&480&Pointer for a determinant term\\
\modu{ReplayQueryLinks} &40&480&Pointer for a query term\\
\modu{ReplayRecordsN0}--\src{Sic4/ReplayRecordsN16}{N16}&272&64&Graph node\\
\modu{ReplayRecordsDict}&152&128&Dictionary graph\\
\modu{ReplayRecordsRows}&248&64&Unsigned graph row\\
\bottomrule
\end{tabular}
\end{table}

\paragraph{Queries.}
In \modu{ReplayQueryWords} take one literal $v$ per query $\chi$,
starting at 0. Its first fields give the number of auxiliary vertices
$n=\min(4,[v]_{0,3})$, the total length $d=\min(24,[v]_{3,5})$ and
the second circuit length $b=\min(d,[v]_{8,5})$. Starting at bit 13,
read $d$ three-bit vertex labels. The marks are $0,1,2$ and the
auxiliaries are $3,\ldots,2+n$. Split the list after $d-b$ labels.
Close each nonempty part into a directed circuit. A one-letter part
gives a loop. The labels determine the graph, so the cached key is
unnecessary.

For the five terms of \eqref{eq:ie}, replace the three marks by
\[
          (0,1,2),\quad (0,0,1),\quad (0,1,0),\quad
          (0,1,1),\quad (0,0,0)
\]
respectively. Number the auxiliary vertices consecutively after the
remaining marks. Check the graphs against pointers $5\chi+j$ in
\modu{ReplayQueryLinks}, $0\le j<5$. Combine their rows with weights
$(1,-1,-1,-1,2)$ to obtain $Q_\chi$. The child rows already include
the factors for deleting loops.

\paragraph{Permutations.}
For both pointers and determinants the permutation $\pi_{n,t}$ is
defined recursively. Start with the unique permutation on zero
letters. For $n>0$ write $t=a(n-1)!+b$ with $0\le b<(n-1)!$.
Extend $\pi_{n-1,b}$ to fix 0 by shifting its labels up by one, then
apply the transposition $(0\,a)$ to the output, doing nothing if $a=0$.
Thus every nonzero digit $a$ changes the sign. This is the order in
\modu{AnchorErrorsOrder}.

\paragraph{Determinants.}
For each of the 8,194 initial slots $j$, read \texttt{position}$(j)$
in \modu{ReplayPositions}. A zero requires an empty row. Otherwise set
$k=\texttt{position}(j)-1$. Of the 6,645 minors, minor $k$ has base
word $v$ in \modu{ReplayMinorShape}. Read $[v]_{16,5}$ arcs from bit 51.
The five row and column endpoints come from the eighteen types in
\modu{ReplayTipIndex}. Reduce record $k$ of the type list modulo 18 to
obtain $t$, and take field $t$ of width 32 in the single literal
\texttt{descriptor}. For this field $f$ put
\[
 n=5+([f]_{0,2}\bmod 3),\quad
 i_s=[f]_{2+3s,3}\bmod n,\quad
 j_s=[f]_{17+3s,3}\bmod n\qquad (0\le s<5).
\]
Use these $n$ vertices also for the base. For $0\le l<120$, add
$i_s\to j_{\pi_{5,l}(s)}$ for every $s$, leaving the base unchanged.
Check balance and compare with pointer $120k+l$ in
\modu{ReplayMinorLinks}. Summing the rows with their permutation
signs gives $L_j$ by \eqref{eq:minors}. See \modu{ReplayPatterns}.

\subsection{Graph nodes and their rows}\label{app:nodes}

Use one column $z$ with $z_g=D_{E_g}$ for dictionary graph $g$,
$1\le g\le12395$. In its word $v$ the vertex count is
$1+([v]_{0,3}\bmod7)$ and $[v]_{3,5}$ arcs start at bit 8.
A graph row with word $r$ in \modu{ReplayRecordsRows} has
$[r]_{0,8}$ terms. At $s=8+40j$ term $j$ contributes
$[r]_{s+14,26}\,z_{[r]_{s,14}}$. Add repeated terms.

Read the 1,090,840 nodes of \modu{ReplayRecords} by increasing address.
The files numbered 0 through 15 contain 65,536 nodes each and file
16 contains the rest. The fields of a node word $v$ are as follows.
\[
\begin{array}{c|rrrrrrr}
 &\text{arcs}&d&f&\text{opcode}&\text{arguments}&\text{row}&
          \text{left, right}\\ \hline
 \text{start bit}&0&144&149&152&160&176&192,\ 232\\
 \text{width}&6d&5&3&8&5\cdot3&16&40,\ 40
\end{array}
\]
Here $d\le24$ is the number of arcs. Read the indicated arguments
as successive three-bit fields modulo 7. Graphs use slots $0,\ldots,6$
with $f$ unused slots. Compare arc multisets and $f$, even when a
vertex has no incident arc. Equivalently, on all seven slots the graph
difference is $16^f$ times the value of the row. This distinguishes
an isolated vertex, which contributes 16, from padding.

\paragraph{Pointers.}
A pointer $p$ has address $[p]_{0,21}$, permutation number
$[p]_{21,13}\bmod 7!$ and reversal bit $[p]_{34,1}$. Pad a requested
graph on $n$ vertices with $7-n$ unused slots. Apply the specified
permutation on seven slots to the requested labels and reverse all arcs
if indicated. The result must equal the stored graph. In particular,
to go from the stored graph back to the requested labels use the
\emph{inverse} permutation. Internal node references must be positive
and strictly earlier. For opcode 5 the left pointer refers directly
to the dictionary. See \modu{ReplayGraph}.

\paragraph{Local checks.}
Check that the graph is balanced. Write $R,S$ for the rows at the left
and right pointers when used, and put $c_d=5$ for even $d$ and $1$
for odd $d$. Check each indicated arc before removing it. In a
contraction the listed incidences at $v$ must be exhaustive.
Compare the stored row with the following expression, coordinate by
coordinate, using the child graphs specified here.
\begin{description}[leftmargin=2.7em,labelwidth=2em,labelsep=.7em,
  style=multiline,font=\normalfont\bfseries,itemsep=2pt]
\item[0] Require $d<9$. The row is zero.
\item[1] At argument $a$ delete one loop. The row is $c_dR$.
\item[2] For $(v,a,b)$ replace $a\to v\to b$ by $a\to b$ and
vacate $v$. The row is $4c_dR$.
\item[3] For $(v,a,b,c,e)$ replace $a\to v\to b$ and $c\to v\to e$
by $a\to b,c\to e$ on the left and $a\to e,c\to b$ on the right.
Vacate $v$ in each case. The row is $4(R+S)$.
\item[4] For distinct $(v,i)$ remove one pair $v\to i,i\to v$.
Keep the remaining graph on the left. On the right also replace $v$
by $i$ in every remaining arc and vacate $v$. The row is $R+4S$.
\item[5] For argument $e$ and dictionary address $g$, check that the
permuted, possibly reversed graph is $E_g$ with $e$ additional
isolated vertices. The row represents $16^e z_g$.
\end{description}
Vacating a slot increases $f$ by one. New loops remain in the child
graph. In cases 2 and 3 all listed neighbours must differ from $v$.
The factors follow from the normalization of $D_E$ in
Section~\ref{sec:graphs}.

\subsection{Integer elimination and the common coordinates}\label{app:elim}

Use \modu{ReplayLinearRows} to pass from local positions to dictionary
numbers. Concatenate the \texttt{lookupL} lists of hexadecimal words.
For word $v$ at index $\lfloor i/32\rfloor$, put
\[
  g(i)=[v]_{14(i\bmod32),14},\qquad \xi_i=z_{g(i)}.
\]
Thus $g$ is \texttt{graphID} and $P_0z=(\xi_0,\ldots,\xi_{540})^\T$.
The \texttt{initialL} and \texttt{queryL} lists give, respectively,
\texttt{startCode}$(j)$ for $0\le j<8194$ and \texttt{rawCode}$(\chi)$
for $0\le\chi<11792$. For $8194\le j<17937$ take
\texttt{goalCode}$(j-8194)$ in \modu{ReplayLinearGoals}. Each of these
three arrays uses one hexadecimal literal per row.

These rows act on $\xi$. A word $v$ contains $[v]_{0,11}$ terms
starting at bit 11. Each term gives a 13-bit gap followed by a
43-bit coefficient biased by $2^{42}$. Starting at position zero,
add each gap before recording the coefficient. Convert positions $i$
to $g(i)$ to compare the initial and raw rows with the signed sums
$L_j$ and $Q_\chi$ of Appendix~\ref{app:roots}. For the elimination
itself keep local positions. Denote the local rows by $\ell_j$ (initial
and derived) and $r_\chi$ (raw).

A combination word $v$ gives $m=\max(1,[v]_{0,24})$ and $[v]_{24,11}$
terms starting at bit 35. Each term gives a 15-bit row number $i$
and a 43-bit coefficient biased by $2^{42}$. Sum coefficients at index
$i$ to obtain $a_i$. Only indices below the indicated bound contribute.
\begin{itemize}[itemsep=2pt]
\item For $8194\le j<17937$, read \texttt{useCode}$(j-8194)$ in
\modu{ReplayLinearUses}. Check $m\ell_j+\sum_{i<j}a_i\ell_i=0$.
\item For query $\chi$, let $b_\chi=dU_\chi$ with $d$ from
Appendix~\ref{app:query}. Extend it to a row $\widetilde b_\chi$ by
copying coefficients 245 and 256 to positions 539 and 540, respectively,
and setting all subsequent entries to zero. Use \texttt{finalCode}$(\chi)$
in \modu{ReplayLinearFinal} to check
\begin{equation}\label{eq:finalrow}
   m\big(d r_\chi-\widetilde b_\chi\big)
           +\sum_{i<17937}a_i\ell_i=0 .
\end{equation}
\end{itemize}
These are integer equalities in every coordinate. As $\ell_j\xi=0$
for all $j$, the last identity gives $Q_\chi z=U_\chi w$, where
\[
 w_i=\xi_i+\mathbf1_{\{i=245\}}\xi_{539}
             +\mathbf1_{\{i=256\}}\xi_{540}\qquad(0\le i<539).
\]
The two mergers in \modu{ReplayLinearTarget} thus apply to every
query in every block. The \archivefile{proofs/graph-replay.md}{graph
reduction notes} trace the same argument through \modu{ReplaySpan}.

\subsection{Eliminating a graph with one determinant}\label{app:worked}

Consider entry $(78,2)$ of block 1, of charge $(1,0,-1)$.
Row 78 has two auxiliary vertices $3,4$ with signed triples
$(2,-2,1)$ and $(-1,2,-2)$, one arc $3\to4$ and $r=0$.
Row 2 has no auxiliary vertex and $r=-1$. With marks $0,1,2$, the
targets of the glued graph, in source order, are
\[
          (133,\ 244,\ 003,\ 114,\ 022).
\]
Each digit is one target. The selector gives $\chi=2686$.
Its graph word traces the same 15 arcs in one circuit,
\[
        0,3,4,2,3,1,4,2,0,3,1,4,0,1,2,0 .
\]

\paragraph{The five terms.}
The five pointers have addresses $9467,3328,1049,3328,170$ in order.
For instance, the third pointer $\mathtt{0xc6c00419}$ gives address
1049, permutation number 1590 and no reversal.
Before the signs of \eqref{eq:ie}, their rows give
\[
             z_{16},\quad 0,\quad 40z_1,\quad 0,\quad 0 .
\]
For example, node 9467 uses opcode 5 with no extra isolated vertices.
The permutation numbered 246, namely $(1\,3\,4)$ on the seven slots,
takes the target lists above to dictionary graph 16.

The factor 40 can be read directly from the graph. Identify $0=2$,
keeping the name 0. Deleting the two loops gives a factor 5. Remove
the opposite pair on $0,1$. The remaining arcs, with exponents for
multiplicities, are
\[
      (0\to3)^3,\quad(1\to4)^2,\quad(3\to1)^2,\quad
      3\to4,\quad(4\to0)^3 .
\]
Contracting vertex 1 gives the tripled triangle in both pairings,
hence $8z_1$. The other branch, identifying 1 with 0, contributes
zero. Removing two opposite pairs on $0,3$ there leaves seven arcs,
and the identification term has at most two vertices. This also
proves vanishing when all three marks coincide.
For either of the other pair identifications, deleting one loop
leaves fourteen arcs. Remove two opposite pairs on one edge, deleting
the second as two loops if the first step identifies the endpoints.
A pair on a different edge survives in every branch. Removing it
leaves eight arcs, so the short-graph rule applies.
Thus $Q_{2686}z=z_{16}-40z_1$.

\paragraph{The first minor.}
Here $\texttt{position}(0)=1$. On $\mathbb Z/5\mathbb Z$ the base
of minor 0 consists of the ten arcs $i\to i-1,i\to i-2$. Both
endpoint lists are $(0,1,2,3,4)$. Add the five arcs
$i\to\pi_{5,l}(i)$ and reduce by the rules of Section~\ref{sec:graphs}.
Table~\ref{tab:firstminor} lists the nonzero rows before applying
the signs. For instance, $l=93,119$ give the shifts by $-2,-1$,
respectively. Both permutations are even. The latter leads back to node 9467.

Checking the signed values takes only 28 graphs. Conjugation by
the shift $i\mapsto i+1$ relabels the graph and preserves the sign.
The permutations commuting with this shift are the five translations,
since the image of 0 determines every other image. The other 115
permutations form 23 orbits of size five.

\begin{table}[htbp]
\centering\small
\caption{Minor 0. Each listed permutation contributes the indicated
row with the displayed sign. All omitted permutations give zero.}
\label{tab:firstminor}
\begin{tabular}{@{}rrcrl@{}}
\toprule
Node & Row number & Sign & Row value & Permutation numbers $l$\\
\midrule
29138 & 11   & $+$ & $16z_1$ & $39,45,69,81,83$\\
29165 & 11   & $-$ & $16z_1$ & $67,88,92,94,112$\\
29145 & 319  & $+$ & $32z_1$ & $47,87,95,107,117$\\
29113 & 150  & $+$ & $80z_1$ & $19,22,74,84,100$\\
29117 & 150  & $-$ & $80z_1$ & $21,46,75,80,91$\\
29118 & 150  & $-$ & $80z_1$ & $23,86,101,115,118$\\
2983  & 442  & $+$ & $z_{15}$ & $93$\\
9467  & 1896 & $+$ & $z_{16}$ & $119$\\
\bottomrule
\end{tabular}
\end{table}

The two groups with coefficient 16 cancel. The coefficient of $z_1$
is $5\cdot32-5\cdot80=-240$, giving
\[
            L_0z=-240z_1+z_{15}+z_{16}=0 .
\]
In local positions $(0,10,542)$, whose dictionary numbers are
$(1,15,16)$, the raw row is $(-40,0,1)$ and the initial row is
$(-240,1,1)$. Subtraction eliminates position 542. In
\eqref{eq:finalrow} this is $m=d=1$, $a_0=-1$, with all other
$a_i=0$. Neither retained position is merged. Restoring the factor
$q$ gives
\[
        (\Delta_{(1,0,-1)})_{78,2}
           =q(z_{16}-40z_1)=q(200w_0-w_{10}).
\]
The word $\mathtt{0x7ffffffffe0540000000c800008001}$ in
\modu{AnchorQueryRows} gives precisely these two coefficients.

\clearpage
\pdfbookmark[1]{Acknowledgments}{acknowledgments}
\section*{Acknowledgments}
I used OpenAI Codex to explore proof strategies, develop the graph
reduction and separation arguments, generate certificates, write and
debug the Lean proofs and verification programs, and draft and revise
the English exposition of this paper. I take responsibility for the
mathematical claims, proofs and accompanying materials.

\pdfbookmark[1]{References}{references}

\end{document}